\documentclass[a4paper,11pt,reqno]{amsart}
\usepackage{amssymb,amsmath,hyperref}
\title[On the tail of a certain bilateral series]{The tale of a universal mock theta function of Gordon and McIntosh and a generating function arising from certain two-color partitions}

\author{Eric T. Mortenson}
\address{Department of Mathematics and Computer Science, Saint Petersburg State University, Saint Petersburg,  Russia, 199178}
\email{etmortenson@gmail.com}

\newtheorem{theorem}{Theorem}

\newtheorem{proposition}[theorem]{Proposition}
\theoremstyle{definition}

\newtheorem{claim}[theorem]{Claim}

\numberwithin{theorem}{section} 
\numberwithin{equation}{section}

\makeatletter
\@namedef{subjclassname@2020}{\textup{2020} Mathematics Subject Classification}
\makeatother

\begin{document}

\date{14 December 2026}



\begin{abstract}
Zudilin's approach to Ramanujan's claims for radial limits of mock theta functions was to extend the mock theta function to a bilateral series, whose (mock) modular behaviour could be evaluated.  The evaluation of the bilateral extension contributes to the aproximating theta function, and the tail of the bilateral extension contributes to the bound of the asymptotic behaviour in the radial limit.  It turns out that the tail of the bilateral extension of the universal mock theta function of Gordon and McIntosh specializes to Andrews and Bachraoui's recently obtained generating function for certain two-color partitions.  Andrews and Bachraoui speculated about the Hecke-sum form and the (mixed) mock modular behaviour of their generating function.  They also made a conjecture for their generating function. Here we discuss how their speculations compare to what was already in the literature,  and we give a new proof of their conjecture.
\end{abstract}

\maketitle



  \section{Introduction}

In his last letter to Hardy, Ramanujan gave a list of seventeen functions which he called ``mock theta functions.''  Ramanujan stated that mock theta functions  have asymptotic properties similar to those of theta functions, but that they are not theta functions.  For the third-order mock theta function $f_{3}(q)$, he made a specific claim about its asymptotic behaviour.     We introduce some notation in order to state Ramanujan's claim.

Let $q$ be a complex number, $0<|q|<1$.  To state the third-order mock theta function $f_{3}(q)$ we recall the $q$-Pochhammer notation 
\begin{equation*}
(x)_n=(x;q)_n:=\prod_{i=0}^{n-1}(1-q^ix), \ \ (x)_{\infty}=(x;q)_{\infty}:=\prod_{i\ge 0}(1-q^ix).
\end{equation*}
The third-order mock theta function then reads
\begin{align}
f_{3}(q):=\sum_{n=0}^{\infty}\frac{q^{n^2}}{(-q;q)_n^2}=1+\sum_{n=1}^{\infty}\frac{q^{n^2}}{(1+q)^2(1+q^2)^2\cdots(1+q^n)^2}.
\label{equation:f-def}
\end{align}

To state the rest of Ramanujan's claim, we need to introduce theta functions, for which, we will use the following notation:
\begin{gather*}
 j(x;q):=(x)_{\infty}(q/x)_{\infty}(q)_{\infty}=\sum_{n}(-1)^nq^{\binom{n}{2}}x^n,
\end{gather*}
but for most situations, we will use the more compact forms:
\begin{equation*}
J_{a,m}:=j(q^{a};q^{m}), \ \overline{J}_{a,m}:=j(-q^{a};q^{m}),\  \textup{and} \ J_{m}:=J_{m,3m}=\prod_{\ge 1}(1-q^{mi}).
\end{equation*}
In the claim, we find the following theta function:
\begin{align}
b(q):&=(1-q)(1-q^3)(1-q^5)\cdots \times(1-2q+2q^4-2q^9+\cdots)\label{equation:b-def}\\
&=(q;q^2)_{\infty}\sum_{n=-\infty}^{\infty}(-1)^nq^{n^2}=J_{1,2}^2/J_1.\notag
\end{align}

This brings us to
\begin{claim}[Ramanujan] As $q$ approaches an even root of unity of order $2k$, the difference $f_{3}(q)-(-1)^kb(q)$ is absolutely bounded.
\end{claim}

Folsom, Ono, and Rhoades proved Ramanujan's claim and gave an explicit bound:
\begin{theorem}\cite{FOR1,FOR2} \label{theorem:thm-for} If $\zeta$ is a primitive even order $2k$ root of unity, then, as $q$ approaches $\zeta$ radially within the unit disk, we have that
\begin{equation*}
\lim_{q\rightarrow \zeta} \Big ( f_{3}(q)-(-1)^kb(q)\Big )=-4\cdot \sum_{n=0}^{k-1}(1+\zeta)^2(1+\zeta^2)^2\cdots(1+\zeta^n)^2\zeta^{n+1}.
\end{equation*}
\end{theorem}

Zudilin's approach to giving a new proof of Theorem \ref{theorem:thm-for}  was to complete the third-order mock theta function $f_{3}(q)$ to a bilateral series \cite{Zu}.  The $q$-hypergeometric series in (\ref{equation:f-def}) is a unilateral series in the sense that the lower summation limit is finite but the upper limit is infinite.   A bilateral series is such that both the upper and lower limits are infinite.  For the the function $f_{3}(q)$, we have
\begin{equation}
\sum_{n=-\infty}^{\infty}\frac{q^{n^2}}{(-q;q)_n^2}=\sum_{n=0}^{\infty}\frac{q^{n^2}}{(-q;q)_n^2}+\sum_{n=-\infty}^{-1}\frac{q^{n^2}}{(-q;q)_n^2}.\label{equation:bilat-ex}
\end{equation}
The sum $\sum_{n=-\infty}^{-1}$ on the right-hand side of (\ref{equation:bilat-ex}) is called the {\em tail} of the bilateral series.  The bilateral series of Zudilin evaluates to mock modular behaviour.

Prior to Zudilin's work, the author had extended two-parameter mock theta functions found in Ramanujan's lost notebook to bilateral series with mock modular behaviour \cite{Mo1}.  In the process, the author found the Hecke-type double-sum forms and Appell function forms of the {\em tails} of the bilateral series \cite{Mo1}.   We will define Appell functions as follows \cite{HM}
\begin{equation}
m(x,z;q):=\frac{1}{j(z;q)}\sum_{r=-\infty}^{\infty}\frac{(-1)^rq^{\binom{r}{2}}z^r}{1-q^{r-1}xz}.\label{equation:mdef-eq}
\end{equation}
Appell functions are the building blocks of Ramanujan's classical mock theta functions \cite[Section $5$]{HM}.  We point out that \cite{BKLR} considers radial limits of known mock theta functions that can be completed to bilateral series with modular behaviour. 

In light of Zudilin's work, the author found radial limit results for the bilateral series found in \cite{Mo1}, see \cite{Mo2016}.  In addition the author also found the bilateral completion for Gordon and McIntosh's universal mock theta function \cite[$(4.11)$]{GM}:
\begin{equation}
g_2(x;q):=\sum_{n=0}^{\infty}\frac{q^{\tfrac{1}{2}n(n+1)}(-q;q)_n}{(x;q)_{n+1}(q/x)_{n+1}},
\end{equation}
with \cite[$(4.7)$]{GM} and \cite[$(4.10)$]{GM} we have the Appell function form:
\begin{equation}
g_2(x;q)=\frac{J_2^3}{J_{1,2}j(x^2;q^2)}-xq^{-1}m(x^2q^{-1},q;q^2).\label{equation:g2-mxqz}
\end{equation}
All of the even-ordered mock theta functions can be expressed in terms of $g_{2}(x;q)$.   For example, the second-order $B_2(q)$ from \cite[$(5.2)$]{GM} can be expressed
\begin{equation*}
B_2(q):=\sum_{n\ge 0}\frac{q^{n}(-q;q^2)_n}{(q;q^2)_{n+1}}=\sum_{n\ge 0}\frac{q^{n^2+n}(-q^2;q^2)_n}{(q;q^2)_{n+1}^2}=g_2(q;q^2).
\end{equation*}
The odd-ordered mock theta functions can be expressed in terms of a different universal mock theta functions \cite[Section 5]{HM}.  

The tail of the bilateral completion of $g_{2}(x;q)$ can be expressed \cite[(5.3)]{Mo2016}
\begin{equation}
F(x;q):=\sum_{n=-\infty}^{-1}\frac{q^{\tfrac{1}{2}n(n+1)}(-q;q)_n}{(x;q)_{n+1}(q/x)_{n+1}}
=\sum_{n=0}^{\infty}\frac{1}{2}\frac{q^n(q/x;q)_n(x;q)_n}{(-q;q)_n}\label{equation:tail-def}
\end{equation}
The tail enjoys the following Hecke-type sum \cite[(5.11)]{Mo2016}:
\begin{equation}
2J_2F(x;q)=f_{1,3,6}(xq,q^5;q)+qf_{1,3,6}(xq^2,q^7;q),\label{equation:tail-hecke}
\end{equation}
where we use the following building block
\begin{equation*}
f_{a,b,c}(x,y;q):=\Big (\sum_{r,s\ge0} -\sum_{r,s<0}\Big ) (-1)^{r+s}x^ry^sq^{a\binom{r}{2}+brs+c\binom{s}{2}}.
\end{equation*}
The Appell function form reads \cite[Theorem 5.1]{Mo2016}
\begin{equation}
F(x;q)=xq^{-1}m(x^{2}q^{-1},-1;q^{2})-\frac{j(x;q)}{2J_2}g_{3}(-x;q)-\frac{1}{2x}\frac{J_{2,4}^2j(x;q)}{j(-x;q)j(-qx^2;q^2)},
\label{equation:tail-mock}
\end{equation}
where we have used the universal mock theta function for odd-orders
\begin{equation*}
g_3(x;q):=x^{-1}\Big ( -1 +\sum_{n=0}^{\infty}\frac{q^{n^2}}{(x)_{n+1}(q/x)_{n}} \Big )
=\sum_{n=0}^{\infty}\frac{q^{n(n+1)}}{(x)_{n+1}(q/x)_{n+1}}.
\end{equation*}

Using the bilateral completion of Gordon and McIntosh's function, the author was able to establish radial limits for even-ordered mock theta functions.  For example:  If $\zeta$ is a primitive odd-order $2k+1$ root of unity, then, as $q$ approaches $\zeta$ radially within the unit disk, we have that \cite[Corollary 5.3]{Mo2016}
\begin{equation*}
\lim_{q\rightarrow \zeta} \Big ( B_2(q)-\frac{J_4^5}{J_2^4}-\frac{1}{4}q^{-1}\frac{J_4^{17}}{J_2^8J_8^8}+\frac{1}{4}q^{-1}\frac{J_4J_1^4}{J_2^2J_8^2}\Big )=-\frac{1}{2}\sum_{n=0}^{k}\frac{\zeta^{2n}(\zeta;\zeta^2)_n^2}{(-\zeta^2;\zeta^2)_{n}}.
\end{equation*}

It turns out, that the bilateral tail of Gordon and  McIntosh's function gives a function studied by Andrews and Bachraoui.  Let us consider the specialization $(x,q)\to(q,q^2)$ in (\ref{equation:tail-def}):
\begin{equation*}
2F(q;q^2)=\sum_{n=0}^{\infty}\frac{q^{2n}(q;q^2)_{n}^2}{(-q^2;q^2)_{n}}.
\end{equation*}
We point out that the right-hand side
\begin{equation*}
S(q):=\sum_{n=0}^{\infty}\frac{q^{2n}(q;q^2)_{n}^2}{(-q^2;q^2)_{n}}
\end{equation*}
is a function recently obtained by Andrews and Bachraoui in the study of two-color partitions with odd smallest part and certain restrictions on the even parts \cite{AB}.

Andrews and Bachraoui speculated about $S(q)$'s Hecke-sum form and its mock modular behaviour.  However, from (\ref{equation:tail-hecke}) we see that we have
\begin{align*}
J_{4}S(q)=f_{1,3,6}(q^{3},q^{10};q^{2})+q^{2}f_{1,3,6}(q^{5},q^{14};q^{2})
\end{align*}
and from (\ref{equation:tail-mock}) we have that
\begin{align*}
qS(q)
&=2m(1,-1;q^4)-\frac{j(q;q^2)}{J_{4}}qg_{3}(-q;q^2)
-\frac{1}{2}\frac{J_{4}^7}{J_{8}^4}\frac{J_{1}^4}{J_{2}^6}.
\end{align*}

Andrews and Bachaouri made an explicit conjecture for $S(q)$.  To state the conjecture, we first define the sieving operator 
 \begin{equation*}
 f(q)\mid S_{N,r}:=\sum_{n\equiv r \pmod N} c(n)q^{n}.
 \end{equation*}
Andrews and Bachraoui conjectured \cite[Conjecture 1.4]{AB}:
 \begin{equation}
\left (  (q^4;q^4)_{\infty}S(q) \right ) \mid S_{2,0}
=\sum_{n\ge 0 }(-1)^{n}q^{6n^2+4n}(1+q^{4n+2})\sum_{|j|\le n}(-1)^{j}q^{-2j^2}. \label{equation:AB-Conjecture}
 \end{equation}
 
 We prove the conjecture through two propositions.  The first proposition evaluates the left-hand side of the conjecture, and the second proposition evaluates the right-hand side of the conjecture.  The propositions read
 \begin{proposition}\label{prop:LHS} It holds
 \begin{equation*}
 \left (   (q^4;q^4)_{\infty} S(q) \right )  \mid S_{2,0}=q^{-1}j(-q;q^2)m(q,-1;q^6)-q^{-1}j(q;q^2)m(-q,-1;q^6).
   \end{equation*}
 \end{proposition}
 \begin{proposition}\label{prop:RHS} It holds
 \begin{align*}
 \sum_{n\ge 0 }(-1)^{n}q^{6n^2+4n}&(1+q^{4n+2})\sum_{|j|\le n}(-1)^{j}q^{-2j^2}\\
 &=q^{-1}j(-q;q^2)m(q,-1;q^6)-q^{-1}j(q;q^2)m(-q,-1;q^6).
 \end{align*}
 \end{proposition}
 
 We note that Bringmann and Banerjee \cite{BB} gave the first proof of the conjecture using mock modularity.  In their paper, they also raised the question about the odd analog of the conjecture.  This question was then answered by Andrews and Bachraoui \cite{AB2}. 
 
In Section \ref{section:LHS}, we prove Proposition \ref{prop:LHS}.   In Section \ref{section:RHS}, we prove Proposition \ref{prop:RHS}.

\section{Proof of Proposition \ref{prop:LHS}} \label{section:LHS}
We recall a theorem.
\begin{theorem} \cite[Theorem 6.1]{Mo2016} We have
\begin{align*}
\frac{1}{2}\sum_{n=0}^{\infty}&\frac{q^{n}(q/x;q)_{n}(x;q)_{n}}{(-q;q)_{n}}\\
&=\frac{x}{q}m(x^2q^{-1},-1;q^2)-\frac{j(x;q)}{2J_{2}}g_{3}(-x;q)
-\frac{1}{2x}\frac{J_{2,4}^2j(x;q)}{j(-x;q)j(-qx^2;q^2)}.
\end{align*}
\end{theorem}
Let us make the substitution $(x,q)\to(q,q^2)$.  This gives
\begin{align*}
\frac{1}{2}\sum_{n=0}^{\infty}\frac{q^{2n}(q;q^2)_{n}^2}{(-q^2;q^2)_{n}}
&=\frac{1}{q}m(1,-1;q^4)-\frac{j(q;q^2)}{2J_{4}}g_{3}(-q;q^2)
-\frac{1}{2q}\frac{J_{4,8}^2j(q;q^2)}{j(-q;q^2)j(-q^4;q^4)}.
\end{align*}
Rewriting the above in terms of $S(q)$ gives
\begin{align*}
qS(q)
&=2m(1,-1;q^4)-\frac{j(q;q^2)}{J_{4}}qg_{3}(-q;q^2)
-\frac{J_{4,8}^2j(q;q^2)}{j(-q;q^2)j(-q^4;q^4)}\\
&=2m(1,-1;q^4)-\frac{j(q;q^2)}{J_{4}}qg_{3}(-q;q^2)
-\frac{1}{2}\frac{J_{4}^7}{J_{8}^4}\frac{J_{1}^4}{J_{2}^6}.
\end{align*}
We recall a useful identity for Appell functions \cite[Theorem 3.3]{HM}
\begin{equation}
m(x,q,z_1)-m(x,q,z_0)=\frac{z_0J_1^3j(z_1/z_0;q)j(xz_0z_1;q)}{j(z_0;q)j(z_1;q)j(xz_0;q)j(xz_1;q)}.\label{equation:m-change-z}
\end{equation}
Using (\ref{equation:m-change-z}), we can rewrite an Appell function to get
\begin{align*}
m(1,-1;q^4)
=m(1,-q;q^4)-q\frac{J_{4}^3j(q^{-1};q^4)J_{1,4}}{\overline{J}_{0,4}^2\overline{J}_{1,4}}
=m(1,-q;q^4)+\frac{1}{4}\frac{J_{4}^7J_{1}^4}{J_{2}^6J_{8}^4}
\end{align*}
Thus
\begin{align*}
qS(q)
&=2m(1,-q;q^4)-\frac{j(q;q^2)}{J_{4}}qg_{3}(-q;q^2)
+\frac{1}{2}\frac{J_{4}^7J_{1}^4}{J_{2}^6J_{8}^4}
-\frac{1}{2}\frac{J_{4}^7}{J_{8}^4}\frac{J_{1}^4}{J_{2}^6}\\
&=2m(1,-q;q^4)-\frac{j(q;q^2)}{J_{4}}qg_{3}(-q;q^2)
\end{align*}

From \cite[Section 5]{HM}, we can express the second order mock theta function $B_{2}(q)$ and the third order mock theta function $\omega_{3}(q)$ in terms of Appell functions:
\begin{gather*}
B_{2}(q)=-q^{-1}m(1,q;q^4),\\
-q\omega_{3}(q)=-qg_{3}(q;q^2)=m(q,q^2;q^6)+m(q,q^4;q^6).
\end{gather*}
This brings us to
\begin{align*}
qS(q)
&=2qB_{2}(-q)-\frac{j(q;q^2)}{J_{4}}q\omega_{3}(-q),
\end{align*}
or in terms of Appell functions
\begin{align*}
qS(q)
&=2m(1,-q;q^4)-\frac{j(q;q^2)}{J_{4}}\left (m(-q,q^2;q^6)+m(-q,q^4;q^6) \right ). 
\end{align*}
We tweak the above expression to the form of the conjecture
\begin{align*}
J_{4}S(q)
&=2q^{-1}J_{4}m(1,-q;q^4)-j(q;q^2)q^{-1}\left (m(-q,q^2;q^6)+m(-q,q^4;q^6) \right ). 
\end{align*}

We begin to rewrite the summands on the right-hand side in terms of even and odd $q$-exponents.  Focusing on the first Appell function, identity (\ref{equation:m-change-z}) gives
\begin{align*}
m(1,-q;q^4)&=m(1,q^2;q^4)+q^2\frac{J_{4}^3j(-q^{-1};q^4)j(-q^3;q^4)}{\overline{J}_{1,4}^2J_{2,4}^2}
=m(1,q^2;q^4)+q\frac{J_{4}^5}{J_{2}^4}.
\end{align*}
Hence
\begin{align*}
J_{4}S(q)
&=2q^{-1}J_{4}\left ( m(1,q^2;q^4)+q\frac{J_{4}^5}{J_{2}^4} \right ) -q^{-1}j(q;q^2) \left (m(-q,q^2;q^6)+m(-q,q^4;q^6) \right ) \\
&=2q^{-1}J_{4} m(1,q^2;q^4)+2\frac{J_{4}^6}{J_{2}^4}  -q^{-1}j(q;q^2)\left (m(-q,q^2;q^6)+m(-q,q^4;q^6) \right ). 
\end{align*}
We focus on the last two Appell functions.  We define
\begin{equation*}
f(q):=j(q;q^2)\left (m(-q,q^2;q^6)+m(-q,q^4;q^6) \right ) 
\end{equation*}
We want the odd $q$-exponents from $f(q)$.  This is
\begin{equation*}
\frac{1}{2}\left ( f(q)-f(-q)\right ). 
\end{equation*}
We use identity (\ref{equation:m-change-z}) to rewrite the two Appell functions.  We get
\begin{equation*}
m(-q,q^2;q^6)=m(-q,-1;q^6)-\frac{J_{6}^3j(-q^2;q^6)J_{3,6}}{J_{2,6}j(-q^3;q^6)j(-1;q^6)J_{1,6}}
\end{equation*}
and
\begin{equation*}
m(-q,q^4;q^6)=m(-q,-1,q^6)-\frac{J_{6}^3j(-q^2;q^6)J_{1,6}}{J_{2,6}j(-q;q^6)j(-1;q^6)J_{1,6}}.
\end{equation*}
Combining the two Appell functions produces
\begin{align*}
m(-q,q^6;q^2)&+m(q,q^6;q^4)\\
&=2m(-q,-1;q^6)-\frac{J_{6}^3j(-q^2;q^6)}{J_{2,6}j(-1;q^6)J_{1,6}}
\left ( \frac{J_{3,6}}{j(-q^3;q^6)}+\frac{J_{1,6}}{j(-q;q^6)} \right ) \\
&=2m(-q,-1;q^6)-\frac{J_{6}^3j(-q^2;q^6)}{J_{2,6}j(-1;q^6)J_{1,6}}
\left ( \frac{2J_{4,12}J_{8,12}}{j(-q;q^6)j(-q^3;q^6)}\right ),
\end{align*}
where we have used \cite[Proposition 2.2 (2.4d)]{HM} for the last equality.

For reference we now have
\begin{align*}
m(-q,q^2;q^6)&+m(-q,q^4;q^6)\\
&=2m(-q,-1;q^6)-\frac{J_{6}^3j(-q^2;q^6)}{J_{2,6}j(-1;q^6)J_{1,6}}
 \frac{2J_{4,12}J_{8,12}}{j(-q;q^6)j(-q^3;q^6)}
\end{align*}
and
\begin{align*}
m(q,q^2;q^6)&+m(q,q^4;q^6)\\
&=2m(q,-1;q^6)-\frac{J_{6}^3j(-q^2;q^6)}{J_{2,6}j(-1;q^6)j(-q;q^6)}
 \frac{2J_{4,12}J_{8,12}}{J_{1,6}J_{3,6}}.
\end{align*}

Combining the two expressions for Appell functions produces
\begin{align*}
 f(q)-f(-q) &=
J_{1,2}m(-q,q^2;q^6)+J_{1,2}m(-q,q^4;q^6)\\
&\qquad -j(-q;q^2)m(q,q^2;q^6)-j(-q;q^2)m(q,q^4;q^6)\\
& =2J_{1,2}m(-q,-1;q^6)-2j(-q;q^2)m(q,-1;q^6)\\
&\qquad  +\frac{J_{6}^3j(-q^2;q^6)}{J_{2,6}j(-1;q^6)j(-q;q^6)}
 \frac{2J_{4,12}J_{8,12}}{J_{1,6} }
\left (  \frac{j(-q;q^2)}{J_{3,6}}-\frac{J_{1,2}}{j(-q^3;q^6)}\right ).
\end{align*}

We now focus on the term in parentheses and set up for the Weierstrass three-term relation \cite[Proposition 2.1]{HM}.  We have
\begin{align*}
&j(-q;q^2)j(-q^3;q^6)-j(q;q^2)j(q^3;q^6)\\
&\quad =\frac{J_{2}}{J_{6}^{3}}\left (j(-q;q^6)j(-q^3;q^6)j(-q^5;q^6)j(-q^3;q^6)
-j(q;q^6)j(q^3;q^6)j(q^5;q^6)j(q^3;q^6) \right ). 
\end{align*}
In \cite[Proposition 2.1]{HM}, we let $(a,b,c,d;q)\to (-q^2,q^4,q,-q;q^6)$.  This gives
\begin{align*}
&j(-q;q^2)j(-q^3;q^6)-j(q;q^2)j(q^3;q^6)\\
&\qquad =\frac{J_{2}}{J_{6}^{3}}\left (q^3j(-q^6;q^6)j(-q^{-2};q^6)j(-q^2;q^6)j(-1;q^6)\right ) 
=\frac{J_{2}}{J_{6}^{3}} qj(-1;q^6)^2j(-q^{2};q^6)^2. 
\end{align*}
Thus we obtain
\begin{align*}
f(q)-f(-q)& =2J_{1,2}m(-q,-1;q^6)-2j(-q;q^2)m(q,-1;q^6)\\
&\qquad +\frac{J_{6}^3j(-q^2;q^6)}{J_{2,6}j(-1;q^6)j(-q;q^6)}
 \frac{2J_{4,12}J_{8,12}}{J_{1,6} }
\left ( \frac{J_{2}}{J_{6}^{3}}  \frac{qj(-1;q^6)^2j(-q^{2};q^6)^2 }{J_{3,6}j(-q^3;q^6)}\right )\\
&\quad =2J_{1,2}m(-q,-1;q^6)-2j(-q;q^2)m(q,-1;q^6) +4q\frac{J_{4}^6}{J_{2}^4}.
\end{align*}
And finally
\begin{align*}
  J_{4}S(q)   \mid S_{2,0}
&=2\frac{J_{4}^6}{J_{2}^4}  -q^{-1}\frac{1}{2}\left ( f(q)+f(-q)\right )  \\
&=2\frac{J_{4}^6}{J_{2}^4}  -q^{-1}\frac{1}{2}\left ( 2J_{1,2}m(-q,-1;q^6)-2j(-q;q^2)m(q,-1;q^6) +4q\frac{J_{4}^6}{J_{2}^4}
\right )  \\
&=q^{-1}j(-q;q^2)m(q,-1;q^6) -q^{-1} J_{1,2}m(-q,-1;q^6).
\end{align*}

\section{Proof of Proposition \ref{prop:RHS}}\label{section:RHS}

We consider the Hecke-type double-sum:
\begin{equation*}
\sum_{n\ge 0 }(-1)^{n}q^{6n^2+4n}(1+q^{4n+2})\sum_{|j|\le n}(-1)^{j}q^{-2j^2}.
\end{equation*}
We set $r=n+j$, $s=n-j$, i.e. $n=\frac{r+s}{2}$, $j=\frac{r-s}{2}$. This gives
\begin{equation*}
\sum_{r,s\ge 0}(-1)^{r}q^{r^2+4rs+s^2+2r+2s}
+\sum_{r,s\ge 0}(-1)^{r}q^{r^2+4rs+s^2+4r+4+2}.
\end{equation*}
However, we need to consider $r\equiv s \pmod 2$.  Hence for $(r,s)$, we substitute $(2r,2s)$ and $(2r+1,2s+1)$. 
This gives for the first and second sums respectively
\begin{align*}
\sum_{r,s\ge 0 }&(-1)^{r}q^{r^2+4rs+s^2+2r+2s}\\
\to &\sum_{r,s\ge 0}q^{8\binom{r}{2}+16rs+8\binom{s}{2}+8r+8s}
-\sum_{r,s\ge 0 }q^{8\binom{r}{2}+16rs+8\binom{s}{2}+20r+20s+10}\\
&=\sum_{r,s\ge 0}q^{8\binom{r}{2}+16rs+8\binom{s}{2}+8r+8s}
-\sum_{r,s< 0 }q^{8\binom{r}{2}+16rs+8\binom{s}{2}+12r+12s+2}
\end{align*}
and
\begin{align*}
\sum_{r,s\ge 0}&(-1)^{r}q^{r^2+4rs+s^2+4r+4s+2}\\
\to &\sum_{r,s\ge 0}q^{8\binom{r}{2}+16rs+8\binom{s}{2}+12r+12s+2}
-\sum_{r,s\ge 0 }q^{8\binom{r}{2}+16rs+8\binom{s}{2}+24r+24s+16}\\
&=\sum_{r,s\ge 0}q^{8\binom{r}{2}+16rs+8\binom{s}{2}+12r+12s+2}
-\sum_{r,s< 0 }q^{8\binom{r}{2}+16rs+8\binom{s}{2}+8r+8s}.
\end{align*}
So we have
\begin{align*}
\sum_{n\ge 0 }&(-1)^{n}q^{6n^2+4n}(1+q^{4n+2})\sum_{|j|\le n}(-1)^{j}q^{-2j^2}\\
&=f_{1,2,1}(-q^{8},-q^{8};q^8)+q^{2}f_{1,2,1}(-q^{12},-q^{12};q^8)
=f_{1,2,1}(q^3,-q^3;q^2),
\end{align*}
where the last equality follows from \cite[Proposition $6.1$]{HM}.

We recall \cite[Theorem $1.3$]{HM}
\begin{align*}
f_{1,2,1}(x,y;q)&=j(y;q)m(\frac{q^2x}{y^2},-1;q^3)+j(x;q)m(\frac{q^2y}{x^2},-1;q^3)\\
&\qquad -\frac{yJ_{3}^3j(-x/y;q)j(q^2xy;q^3)}{\overline{J}_{0,3}j(-qy^2/x;q^3)j(-qx^2/y;q^3)}.
\end{align*}
Hence
\begin{align*}
f_{1,2,1}(q^3,-q^3;q^2)&=j(-q^3;q^2)m(q,-1;q^6)+j(q^3;q^2)m(-q,-1;q^6)\\
&\qquad +\frac{q^3J_{6}^3j(1;q^2)j(-q^{10};q^6)}{\overline{J}_{0,6}j(-q^{5};q^6)j(q^{5};q^6)}\\
&=q^{-1}j(-q;q^2)m(q,-1;q^6)-q^{-1}j(q;q^2)m(-q,-1;q^6).
\end{align*}
\section*{Acknowledgements}
The work is supported by the Ministry of Science and Higher Education of the Russian
Federation (agreement no. 075-15-2025-343).


\begin{thebibliography}{999999}

\bibitem{AB} G. E. Andrews, M. El Bachraoui, {\em Congruences for two-color partitions with odd smallest part}, arXiv:2410.14190

\bibitem{AB2} G. E. Andrews, M. El Bachraoui, {\em Solutions for Hecke sum questions of Banerjee and Bringmann}, arXiv:2605.15107

\bibitem{BKLR} J. Bajpai, S. Kimport, J. Liang, D. Ma, J. Ricci, {\em Bilateral series and Ramanujan's radial limits}, Proc. Amer. Math. Soc., {\bf 143} (2015), no. 2, 479--492.

\bibitem{BB} K. Banerjee, K. Bringmann, {\em Proof of a conjecture of Andrews and Bachraoui on a Hecke sum}, Ramanujan J., to appear.

\bibitem{GM} B. Gordon, R. McIntosh, {\em A survey of classical mock theta functions}, in: Partitions, $q$-series, and Modular Forms, Developments in Mathematics 2012, vol. 23, 95--144.

\bibitem{HM} D. R. Hickerson, E. T. Mortenson,  {\em Hecke-type double sums, Appell--Lerch sums, and mock theta functions,~I},
 Proc. London Math. Soc. (3) {\bf 109} (2014), no. 2, 382--422. 
 
\bibitem{FOR1} A. Folsom, K. Ono, R. C. Rhoades, {\em Mock theta functions and quantum modular forms}, Forum of Math. Pi (2013), {\bf 1} (2013), e2, 27 pages.

\bibitem{FOR2} A. Folsom, K. Ono, R. C. Rhoades, {\em Ramanujan's radial limits}, Ramanujan 125, 91--102, Contemp. Math., {\bf 627}, Amer. Math. Soc., Providence, RI, 2014.

\bibitem{Mo1} E. T. Mortenson, {\em On the dual nature of partial theta functions and Appell--Lerch sums}, 
Adv. Math. {\bf 264} (2014), 236--260.

\bibitem{Mo2016} E. T. Mortenson, {\em Ramanujan's radial limits and mixed mock modular bilateral $q$-hypergeometric series}, Proc. Edinb. Math. Soc. {\bf 56} (2016), 787--799.

\bibitem{RLN} S. Ramanujan, {\em The Lost Notebook and Other Unpublished Papers}, Narosa Publishing House, New Delhi, 1988.



\bibitem{Zu} W. Zudilin, {\em On three theorems of Folsom, Ono and Rhoades}, Proc. Amer. Math. Soc. {\bf 143} (2015), no. 4, 1471--1476

 \end{thebibliography}
\end{document}